\documentclass[a4paper,11pt,reqno]{amsart}
\usepackage[T1]{fontenc}
\usepackage{lmodern}
\usepackage{amssymb}
\usepackage[margin=29mm]{geometry}
\usepackage{microtype}

\newtheorem{theorem}{Theorem}[section]
\newtheorem{proposition}[theorem]{Proposition}
\newtheorem{lemma}[theorem]{Lemma}
\newtheorem{corollary}[theorem]{Corollary}
\theoremstyle{definition}
\newtheorem{example}[theorem]{Example}
\newtheorem{question}[theorem]{Question}
\DeclareMathOperator{\ord}{ord}
\DeclareMathOperator{\supp}{supp}
\newcommand{\D}{\mathsf D}
\newcommand{\Ds}{\mathsf D^{*}}
\newcommand{\q}{\mathsf q}
\newcommand{\vp}{\mathrm v}
\newcommand{\subg}[1]{\langle #1\rangle}

\title[Two zero-sum subsequences of different forms]%
{Two zero-sum subsequences of different forms over a finite abelian group}
\date{}
\author{Wenkai Yang}
\address{Center for Combinatorics\\
	Nankai University\\
	Tianjin 300071, P.R. China}
\email{9820250116@nankai.edu.cn}

\author{Yuanlin Li*}
\address{Department of Mathematics and Statistics\\
	Brock University\\
	1812 Sir Isaac Brock Way\\
	St. Catharines, ON L2S 3A1, Canada}
\email{yli@brocku.ca}

\thanks{*Corresponding author: Yuanlin Li, E-mail: yli@brocku.ca}



\begin{document}
\begin{abstract}
For a finite abelian group $G$, let $\q'(G)$ denote the smallest integer $t$ such that every sequence over $G$ of length $t$ contains two nonempty zero-sum subsequences of different forms, and let $\D(G)$ be the Davenport constant of $G$.
Gao et al. proved that $\q'(G)=\q(G)$, where $\q(G)$ is defined in terms of families of zero-sum sequences.
For $G = H \oplus C_m$ with $m = \exp(G)$, we prove that $\q(G)$ attains the upper bound $\D(G) + m$ if and only if $\D(G) = \D(H) + m - 1$.
We also establish criteria for $\q(G)$ to attain the lower bound $\D^*(G) + m$ and apply them to obtain $\q(C_2^4 \oplus C_{2n}) = 4n + 4$ for every integer $n \ge 1$. For groups of exponent six, we derive an exact formula for $\q(G)$ in terms of the Davenport constants of quotients of $G$ by cyclic subgroups.
As an application, we determine $\q(C_2^{52} \oplus C_6) = 66$, which lies strictly between the established bounds $64$ and $70$.
\end{abstract}
\maketitle

\section{Introduction}

Let $G$ be a finite abelian group in additive notation.
For a sequence $S$ over $G$, let $|S|$, $\sigma(S)$, $\supp(S)$ and
$\vp_g(S)$ denote its length, its sum, its support and the multiplicity
of $g$ in $S$, respectively. For $k\ge 0$, $g^k$ denotes the sequence
of $k$ copies of $g$, whose sum is $kg$. We use $T\mid S$ for a
subsequence and $ST^{-1}$ for the sequence obtained by deleting $T$.
Two subsequences $T_1,T_2\mid S$ are said to have different \emph{forms} if
there exists $g\in G$ such that $\vp_g(T_1)\ne\vp_g(T_2)$.

The Davenport constant $\D(G)$ is the smallest integer $t$ such that
every sequence $S$ over $G$ with $|S|\ge t$ has a nonempty zero-sum
subsequence. Gao, Li, Peng and Wang~\cite{GLPW} introduced the
invariants $\q'(G)$ and $\q(G)$. The invariant $\q'(G)$ is the smallest
integer $t$ such that every sequence $S$ over $G$ with $|S|\ge t$
has two nonempty zero-sum subsequences of different forms.

For the definition of $\q(G)$, we follow the notation of Gao et
al.~\cite{GHHLYZ}. Let $\mathcal B(G)$ denote the set of all zero-sum
sequences over $G$, including the empty sequence.
For $\Omega\subseteq\mathcal B(G)$, let $\mathsf d_\Omega(G)$ be the
smallest nonnegative integer $t$ such that every sequence $S$ over $G$
with $|S|\ge t$ has a subsequence in $\Omega$. If no such integer
exists, let $\mathsf d_\Omega(G)=\infty$. For each integer $t\ge\D(G)$, let
\[
 \mathsf Q_t(G)=
 \bigcap_{\substack{\Omega\subseteq\mathcal B(G)\\ \mathsf d_\Omega(G)=t}}\Omega .
\]
Then $\q(G)$ is the smallest integer $t\ge\D(G)$ such that
$\mathsf Q_t(G)=\varnothing$.

Throughout the remainder of the paper, let $G$ be nontrivial, with invariant factors
$1<n_1\mid\cdots\mid n_r$. Let $m=n_r=\exp(G)$ and
$\Ds(G)=1+\sum_{i=1}^r(n_i-1)$. We use
$\D(\{0\})=\Ds(\{0\})=1$ and $\q'(\{0\})=2$.
Gao et al.~\cite[Theorem~1.4]{GHHLYZ} proved
\begin{equation}\label{eq:known}
 \Ds(G)+m\ \le\ \q'(G)=\q(G)\ \le\ \D(G)+m .
\end{equation}
Consequently, if $\D(G)=\Ds(G)$, then $\q'(G)=\q(G)=\D(G)+m$.

Our first main result gives sharper bounds for
$\q(G)$ in terms of the Davenport constants of $G$ and its direct summand
$H$. It also characterizes precisely when the upper bound
$\D(G)+m$ is attained.
%Our first theorem sharpens \eqref{eq:known} and characterizes the
%groups for which $\q(G)$ attains the upper bound $\D(G)+m$.

\begin{theorem}\label{thm:endpoints}
Let $G=H\oplus C_m$, where $m=\exp(G)$. Then
\begin{equation}\label{eq:sharper}
 2m-1+\D(H)\le\q(G)\le
 \max\{\,2m-1+\D(H),\ \D(G)+\lfloor m/2\rfloor\,\}.
\end{equation}
Each of the following conditions is necessary and sufficient for
$\q(G)=\D(G)+m$.
\begin{enumerate}
\item[\textup{(i)}] $\D(G)=\D(H)+m-1$.
\item[\textup{(ii)}] There exist a zero-sum free sequence $S$ over $G$
with $|S|=\D(G)-1$ and an element $g\in G$ with $\ord(g)=m$ and
$\vp_g(S)=m-1$.
\end{enumerate}
If $\D(G)+\lfloor m/2\rfloor\le 2m-1+\D(H)$, then
\begin{equation}\label{eq:small}
 \q(G)=2m-1+\D(H)=\Ds(G)+m+\D(H)-\Ds(H).
\end{equation}
\end{theorem}

The difference between the two lower bounds in \eqref{eq:sharper} and
\eqref{eq:known} is $\D(H)-\Ds(H)$, since $\Ds(G)=\Ds(H)+m-1$. For the upper bound,
we have $\D(G)\ge\D(H)+m-1$ by Lemma~\ref{lem:cyclic} and
$\lfloor m/2\rfloor<m$. Thus the new upper bound is smaller than
$\D(G)+m$ precisely when $\D(G)>\D(H)+m-1$. In particular,
the interval in \eqref{eq:sharper} is a proper subinterval of that in
\eqref{eq:known} whenever $\D(G)>\Ds(G)$.

Our second theorem determines a family for which $\q(G)$ attains
the lower bound in \eqref{eq:known}.

\begin{theorem}\label{thm:fixed}
For every integer $n\ge1$, $\q(C_2^4\oplus C_{2n})=4n+4$.
\end{theorem}

For groups of exponent six, the Davenport constants of the quotients
by cyclic subgroups determine $\q(G)$.

\begin{theorem}\label{thm:six}
Let $G$ be a finite abelian group with $\exp(G)=6$. Then
\begin{equation}\label{eq:six}
 \q(G)=\max_{g\in G}\bigl\{2\ord(g)-1+\D(G/\subg{g})\bigr\}.
\end{equation}
Consequently $\q(G)=\Ds(G)+6$ if and only if
$2\ord(g)-1+\D(G/\subg{g})\le\Ds(G)+6$ for every $g\in G$.
\end{theorem}

As an application of Theorem~\ref{thm:endpoints}, we obtain $\Ds(G)+6=64<\q(G)=66<\D(G)+6=70$ where $G=C_2^{52}\oplus C_6$ (see Example~\ref{ex:interval}).
%For example, when $G=C_2^{52}\oplus C_6$, Theorem~\ref{thm:six}
%yields $\Ds(G)+6=64<\q(G)=66<\D(G)+6=70$ (see Example~\ref{ex:interval}).

Section~\ref{sec:bounds} contains the proof of Theorem~\ref{thm:endpoints}
and a further criterion for the lower bound when $m$ is even.
In Section~\ref{sec:applications} we prove Theorems~\ref{thm:fixed}
and~\ref{thm:six} and apply the latter to $C_2^s\oplus C_6$.

\section{Bounds for $\q(G)$}\label{sec:bounds}

\begin{lemma}\label{lem:cyclic}
Let $g\in G$ have order $d$. The maximum length of a sequence having exactly one nonempty zero-sum subsequence form, namely $g^d
$
%The maximum length of a sequence whose
%only nonempty zero-sum subsequence form is $g^d$
equals
$2d-2+\D(G/\subg{g})$. In particular,
\[
 \q(G)=\q'(G)\ge 2d-1+\D(G/\subg{g})
 \quad\text{and}\quad
 \D(G)\ge d-1+\D(G/\subg{g}).
\]
\end{lemma}

\begin{proof}
To bound the length, let $S$ have the stated property and let
$b=\vp_g(S)$. Then $d\le b\le 2d-1$, since $g^{2d}$ would be a second form. The image of $Sg^{-b}$ in $G/\subg{g}$ is zero-sum free.
Indeed, if a nonempty $T\mid Sg^{-b}$ has $\sigma(T)\in\subg{g}$,
then $\sigma(T)+jg=0$ for some $0\le j\le d-1$. Since $T$ is nonempty and $g\nmid T$, the zero-sum subsequence
$Tg^j$ differs from $g^d$.
Hence $|S|\le (2d-1)+\D(G/\subg{g})-1$.

For attainment, let $R$ be a lift of a zero-sum free sequence of
length $\D(G/\subg{g})-1$ over $G/\subg{g}$. Every zero-sum subsequence of
$g^{2d-1}R$ uses only copies of $g$, since any nonempty contribution
from $R$ would have sum zero in $G/\subg{g}$. Thus $g^d$ is the only
nonempty zero-sum form, so $\q'(G)>|g^{2d-1}R|$.
The same projection shows that $g^{d-1}R$
is zero-sum free, which proves the assertion about $\D(G)$.
\end{proof}

\begin{lemma}\label{lem:mixed}
Suppose that $S$ has just one nonempty zero-sum subsequence form $U$
and $|\supp(U)|\ge2$. There exists $g\mid U$ such that, with
$a=\vp_g(U)$, $b=\vp_g(S)$ and $d=\ord(g)$, one has
\begin{equation}\label{eq:delete}
 b<2a,\qquad b<d,\qquad
 |S|-\D(G)+1\le b-a+1\le\min\{a,d-a\}.
\end{equation}
In particular $|S|\le\D(G)+\lfloor m/2\rfloor-1$.
\end{lemma}

\begin{proof}
The forms $U$ and $U^2$ are distinct, so $U^2\nmid S$.
Thus some $g\mid U$ satisfies $b<2a$. Also $b<d$, since otherwise
$g^d$ would be a zero-sum subsequence of $S$ with support $\{g\}$.
Deleting $b-a+1$ copies of $g$ leaves too few copies for $U$ to occur.
The resulting sequence is zero-sum free, of length at most $\D(G)-1$.
This proves the lower estimate in \eqref{eq:delete}. Its upper estimate
follows from $b\le2a-1$ and $b\le d-1$. Finally
$\min\{a,d-a\}\le\lfloor d/2\rfloor\le\lfloor m/2\rfloor$.
\end{proof}

We shall also use a lifting observation. Suppose that $S=g^bR$ with
$g\nmid R$, where $g$ has order $d$ and $b\ge d-1$. If the image
of $R$ in $G/\subg{g}$ has two distinct nonempty zero-sum forms, then
$S$ also has two such forms. Each quotient subsequence has a lift
dividing $R$ whose sum can be cancelled by at most $d-1$ copies of $g$.
If the completed sequences had the same form, their projections after
deletion of all copies of $g$ would also have the same form.

Let $G=H\oplus C_m$, where $H$ is obtained by deleting the last
invariant factor.
Every $g$ of order $m$ satisfies $G/\subg{g}\cong H$. Indeed, for each
prime $p\mid m$, the $p$-primary component of $g$ projects to a
generator of a cyclic factor of largest order in the
$p$-primary component of $G$. The cyclic subgroup generated by this
component of $g$ complements the sum of the remaining factors.
It follows that $G/\subg{g}\cong H$ by the primary decomposition of $G$.

\begin{proof}[Proof of Theorem~\ref{thm:endpoints}]
The lower bound in \eqref{eq:sharper} follows from
Lemma~\ref{lem:cyclic} with $d=m$. By the definition of $\q'(G)$,
there exists a sequence $S$ of length $\q'(G)-1$ with at most one
nonempty zero-sum form. If $S$ is
zero-sum free, its length is at most $\D(G)-1$.
Suppose that $S$ has a unique nonempty zero-sum form $U$.
If $|\supp(U)|\ge 2$, Lemma~\ref{lem:mixed} applies.
It remains to consider $\supp(U)=\{g\}$. Let $d=\ord(g)$.
Since $g^d\mid U$, uniqueness implies $U=g^d$.
For $d=m$, Lemma~\ref{lem:cyclic} bounds $|S|$ by $2m-2+\D(H)$.
For $d<m$, we have $d\le\lfloor m/2\rfloor$ since $d\mid m$, and
$|S|\le 2d-2+\D(G/\subg{g})\le\D(G)+d-1$ by the same lemma.
Since $\q(G)=\q'(G)=|S|+1$ by \eqref{eq:known}, the upper bound follows.

For the upper endpoint, $\D(G)+\lfloor m/2\rfloor<\D(G)+m$,
whereas $2m-1+\D(H)\le\D(G)+m$ by Lemma~\ref{lem:cyclic}.
It follows from \eqref{eq:sharper} that $\q(G)=\D(G)+m$ if and only if
$2m-1+\D(H)=\D(G)+m$, which is condition \textup{(i)}.

To prove that \textup{(i)} implies \textup{(ii)}, let $g$ generate $C_m$
and let $R$ be a zero-sum free sequence over $H$ of length $\D(H)-1$.
The sequence $S=g^{m-1}R$ is zero-sum free by the direct sum
decomposition, and $|S|=\D(G)-1$ by \textup{(i)}.
Conversely, under \textup{(ii)}, let $R=Sg^{-(m-1)}$. The image
of $R$ in $G/\subg{g}$ must be zero-sum free, since
a nonempty subsequence with sum in $\subg{g}$ could be completed
using the $m-1$ copies of $g$. Thus $|R|\le\D(H)-1$, so
$\D(G)\le m-1+\D(H)$. The reverse inequality is Lemma~\ref{lem:cyclic}.

Under the hypothesis of \eqref{eq:small}, both bounds in
\eqref{eq:sharper} equal $2m-1+\D(H)$. The second equality in
\eqref{eq:small} follows from $\Ds(G)=\Ds(H)+m-1$.
\end{proof}

For the lower endpoint, Lemma~\ref{lem:cyclic} shows that
$\q(G)=\Ds(G)+m$ requires $2\ord(g)-1+\D(G/\subg{g})\le\Ds(G)+m$ for
every $g\in G$. For $g=0$ this inequality reduces to $\D(G)\le\Ds(G)+m-1$.
For $\ord(g)=m$ it implies $\D(H)=\Ds(H)$. By \eqref{eq:small}, when
$\D(G)\le\Ds(G)+\lceil m/2\rceil$, the condition $\D(H)=\Ds(H)$
is also sufficient. For even $m$ the next case involves elements of
order $m/2$.

\begin{proposition}\label{prop:critical}
Suppose $m=2n\ge4$, $\D(H)=\Ds(H)$ and $\D(G)=\Ds(G)+n+1$. Then
$\q(G)=\Ds(G)+2n$ if and only if
\begin{equation}\label{eq:half}
 \D(G/\subg{g})\le\Ds(G)+1\qquad\text{for every $g$ of order $n$.}
\end{equation}
If \eqref{eq:half} fails, then $\q(G)=\Ds(G)+2n+1$.
\end{proposition}

\begin{proof}
Let $\ell=\Ds(G)+2n$. For an element of order $n$, the inequality
$2n-1+\D(G/\subg{g})\le\ell$ is precisely \eqref{eq:half}, so necessity
follows from Lemma~\ref{lem:cyclic}.

To prove sufficiency, suppose that \eqref{eq:half} holds and that
$|S|=\ell$. Since $\ell-\D(G)=n-1\ge1$, the sequence $S$ has a
nonempty zero-sum subsequence. If its only form were $g^d$ with
$d=\ord(g)$, then $|S|<\ell$ by Lemma~\ref{lem:cyclic}.
Indeed, for $d=2n$ this follows from $\D(H)=\Ds(H)$, for $d=n$
from \eqref{eq:half}, and for $d<n$ from
$|S|\le\D(G)+d-1\le\ell-1$. Every divisor of $2n$ falls into one of these cases.

It remains to exclude a unique nonempty zero-sum form $U$ with
$|\supp(U)|\ge 2$. With the notation of Lemma~\ref{lem:mixed}, we have
$b-a+1\ge n$ and $a\ge n$ by \eqref{eq:delete}. Hence
$2n-1\le b<d\le2n$, so $d=2n$ and $b=2n-1$.
The sequence $R=Sg^{-b}$ has length
$\ell-(2n-1)=\Ds(G)+1=\D(H)+2n$. Since $G/\subg{g}\cong H$ and $\exp(H)\le 2n$, we have
$|R|\ge\q'(H)$ by \eqref{eq:known} if $H$ is nontrivial, and by
$\q'(\{0\})=2$ otherwise. The two forms in the quotient therefore lift to two forms in $S$.
Thus $\q'(G)\le\ell$, so $\q(G)=\ell$ by \eqref{eq:known}.
The last assertion follows from $\q(G)\le\ell+1$ in \eqref{eq:sharper}.
\end{proof}

\section{The groups $C_2^4\oplus C_{2n}$ and groups of exponent six}\label{sec:applications}

\begin{proof}[Proof of Theorem~\ref{thm:fixed}]
For $G=C_2^4\oplus C_{2n}$ one has $\Ds(G)=2n+4$ and
$\D(C_2^4)=\Ds(C_2^4)=5$. By \eqref{eq:small}, it suffices to
show that $\D(G)\le 3n+4$.

To bound $\D(G)$, we use the projection onto $C_2^5$ obtained by reducing
the last cyclic factor modulo its subgroup of order $n$. Let $\D_n(C_2^5)$
be the smallest integer $t$ such that every sequence over $C_2^5$
of length $t$ has $n$ pairwise disjoint nonempty zero-sum subsequences. For a sequence over $G$ of that
length, the $n$ disjoint subsequences supplied in the quotient have
sums in the kernel $C_n$. Since $\D(C_n)=n$, some nonempty selection
of these sums adds to zero. The product of the corresponding disjoint
subsequences is a nonempty zero-sum subsequence over $G$.
Thus $\D(G)\le\D_n(C_2^5)$.

By Freeze and Schmid~\cite{FS}, $\D_n(C_2^5)=6,10,13,16,19,21,23,26,28$ for $n=1,\ldots,9$,
respectively, and $\D_n(C_2^5)=2n+11$ for $n\ge10$.
Each of the first nine values is at most $3n+4$, and
$2n+11\le3n+4$ for $n\ge10$. Hence $\D(G)\le 3n+4$.
\end{proof}

\begin{example}
Let $H=C_2^4\oplus C_6$. Then $\Ds(H)=10$, and $\D(H)=11$ by Schmid~\cite[p.~2]{Schmid}.
By Theorem~\ref{thm:fixed}, $\q(H)=16$, the lower endpoint.
For $G=H\oplus C_{6t}$ with $t\ge1$, it follows from \eqref{eq:sharper} that
\[
 \q(G)\ge12t-1+\D(H)=12t+10
       >12t+9=\Ds(G)+\exp(G).
\]
Thus adjoining a cyclic factor of order divisible by six forces a
strict inequality at the lower endpoint in this example.
\end{example}

\begin{proof}[Proof of Theorem~\ref{thm:six}]
The lower bound follows from Lemma~\ref{lem:cyclic}. For the upper
bound, let $S$ have length equal to the maximum in \eqref{eq:six}.
Since $g=0$ contributes $\D(G)+1$, $S$ has a nonempty zero-sum subsequence.
If $S$ has only one nonempty zero-sum form $U$, then
$|\supp(U)|\ge 2$ by Lemma~\ref{lem:cyclic}.
We apply Lemma~\ref{lem:mixed} to $S$ and $U$ and use its notation.
Since $b-a+1\ge2$ and $b<2a$, we have $b\ge3$.
The order $d$ divides six and exceeds $b$, so $d=6$ and
$b\in\{3,4,5\}$. Let $R=Sg^{-b}$.

\smallskip\noindent
\textit{Case 1. $b=3$.}
Since $3<2a$ and $3-a+1\ge2$, we have $a=2$.
The image of $R$ in $G/\subg{3g}$ is zero-sum free. In fact, any
nonempty subsequence with sum in $\subg{3g}$ could be completed to
a zero-sum sequence with either zero or three copies of $g$.
Neither completion has the two copies of $g$ required for $U$.
Thus $|S|\le\D(G/\subg{3g})+2$, but $3g$ has order two and contributes
$\D(G/\subg{3g})+3$ to the maximum $|S|$.

\smallskip\noindent
\textit{Case 2. $b=4$.}
Since $4<2a$ and $4-a+1\ge2$, we have $a=3$.
A nonempty subsequence of $R$ with sum in $\subg{2g}$ could be
completed using zero, two or four copies of $g$. Every completion
would differ from $U$ at $g$. Thus $R$ projects to a zero-sum free
sequence in $G/\subg{2g}$, and $|S|\le\D(G/\subg{2g})+3$.
Yet $2g$ has order three and contributes $\D(G/\subg{2g})+5$ to the maximum $|S|$.

\smallskip\noindent
\textit{Case 3. $b=5$.}
Since $\ord(g)=6$, its contribution is $\D(G/\subg{g})+11\le |S|$.
Thus $|R|=|S|-5\ge\D(G/\subg{g})+6$. The quotient $G/\subg{g}$
has exponent at most six, so $|R|\ge\q'(G/\subg{g})$ by
\eqref{eq:known} if the quotient is nontrivial, and by
$\q'(\{0\})=2$ otherwise. The projected sequence has two nonempty
zero-sum forms and the five copies of $g$ suffice to lift both.
This contradicts the uniqueness of $U$. Thus $\q'(G)\le |S|$, which
proves \eqref{eq:six} since $\q(G)=\q'(G)$ by \eqref{eq:known}.
\end{proof}

\begin{corollary}
For $s\ge0$, let $G_s=C_2^s\oplus C_6$. For every $s\ge1$,
\begin{equation}\label{eq:binary}
 \q(G_s)=\max\{s+12,\ \D(G_s)+1,\ \D(G_{s-1})+3\}.
\end{equation}
Thus $\q(G_s)=s+12$ if and only if
$\D(G_s)\le s+11$ and $\D(G_{s-1})\le s+9$. The indices $s\ge1$ at which this
equality holds form an initial interval.
\end{corollary}

\begin{proof}
The decomposition $G_s\cong C_2^{s+1}\oplus C_3$ determines the
quotient by each cyclic subgroup.
An element of order two generates a direct summand in $C_2^{s+1}$,
so its quotient is isomorphic to $G_{s-1}$. An element of order three
generates the $C_3$ component. For an element of order six, its cyclic
subgroup contains its two primary components, so its quotient is
isomorphic to $C_2^s$. The Davenport constant of $C_2^j$ is $j+1$,
since its zero-sum free sequences are precisely the linearly independent
sequences. The four possible orders $1,2,3,6$ therefore contribute
$\D(G_s)+1$, $\D(G_{s-1})+3$, $s+7$ and $s+12$ in Theorem~\ref{thm:six}.

The lower endpoint equals $s+12$, since $\Ds(G_s)=s+6$.
Both inequalities follow from \eqref{eq:binary}. Adjoining a generator of a new $C_2$ summand to
a longest zero-sum free sequence over $G_{s-1}$ shows that
$\D(G_s)\ge\D(G_{s-1})+1$. Hence $\D(G_s)-s$ is nondecreasing
in $s$. Once either inequality fails, it fails at every larger index.
\end{proof}

\begin{example}\label{ex:interval}
For $52\le s\le60$, the lower endpoint, $\q(G_s)$ and the upper
endpoint are $s+12$, $s+14$ and $s+18$, respectively.
Indeed, by Theorem~1.2 of Liu's preprint~\cite{Liu} with parameter $5$,
we have $\D(C_3\oplus C_2^r)=r+11$ for $52\le r\le61$.
The interval endpoints in that theorem are
$2^6-12=52$ and $\lfloor 2^7/\sqrt{3}\rfloor-12=61$.
For $r=s+1$ and $r=s$, the formula yields
$\D(G_s)=s+12$ and $\D(G_{s-1})=s+11$, respectively.
Hence $\q(G_s)=s+14$ by \eqref{eq:binary}. In particular, for $G=C_2^{52}\oplus C_6$,
\[
 \Ds(G)+6=64<\q(G)=66<\D(G)+6=70 .
\]
\end{example}

\begin{corollary}
For all sufficiently large $s$,
\[
 \q(G_s)=
 \begin{cases}
  \D(G_s)+2,&\D(G_s)=\D(G_{s-1})+1,\\
  \D(G_s)+1,&\D(G_s)\ge \D(G_{s-1})+2.
 \end{cases}
\]
Both values occur for infinitely many $s$. The set of indices for
which $\q(G_s)=\D(G_s)+2$ has natural density one. Among $1\le s\le x$,
the number for which $\q(G_s)=\D(G_s)+1$ is at most $2\log_2 x+O(1)$.
\end{corollary}

\begin{proof}
By Theorem~1.1 of Liu's preprint~\cite{Liu} with fixed group $C_3$
and binary rank $s+1$, we have $\D(G_s)-s=2\log_2 s+O(1)$.
Consequently $\D(G_s)+1>s+12$ for all sufficiently large $s$.
In \eqref{eq:binary} it then suffices to compare $\D(G_s)+1$ with
$\D(G_{s-1})+3$. The two stated cases follow since $\D(G_s)\ge \D(G_{s-1})+1$.
For these $s$, both possible values lie strictly between $s+12$ and $\D(G_s)+6$.

To count the second case, observe that it occurs precisely when
$\D(G_s)-s>\D(G_{s-1})-(s-1)$, provided that $s$ is sufficiently large.
The integers $\D(G_s)-s$ form a nondecreasing unbounded sequence,
so it increases strictly at infinitely many indices. Up to $x$ the
number of strict increases is at most
$\D(G_{\lfloor x\rfloor})-\lfloor x\rfloor-\D(G_0)$, since each
positive difference is an integer and the sum of the differences telescopes. The bound
$2\log_2 x+O(1)$ follows. Since this is $o(x)$, the two cases have
densities one and zero, respectively.
\end{proof}

We close the paper with the following question, together with a remark identifying the smallest open exponent.

\begin{question}
Does \eqref{eq:six} hold for every nontrivial finite abelian group $G$?
\end{question}

For a finite abelian $p$-group $G$ we have $\D(G)=\Ds(G)$
\cite[Lemma~4.1]{GHHLYZ}, and hence $\q(G)=\Ds(G)+m$ by \eqref{eq:known}. For an element $g \in G$ of order $m$, the quotient
$G/\subg{g}$ is isomorphic to $H$. Thus, its contribution to the maximum in
\eqref{eq:six} is $2m-1+\D(H)\ge 2m-1+\Ds(H)=\q(G)$, while 
Lemma~\ref{lem:cyclic} bounds every contribution from above by $\q(G)$.
Together with Theorem~\ref{thm:six}, this shows that $10$ is the
smallest exponent for which the arguments above do not establish the
formula for every group of that exponent.

\vskip .5 cm 
\noindent\textbf{Declaration of generative AI and AI-assisted technologies.}
During the preparation of this manuscript, the authors used a large language model to assist with mathematical exploration, verification of arguments, organization, and language editing. After using this tool, the authors reviewed and edited the content as needed and take full responsibility for all mathematical statements, proofs, references, and the final text.
\vskip .5 cm 
\noindent\textbf{Acknowledgements.} This work was supported in part by a Discovery Grant from the Natural Sciences and Engineering Research Council of Canada (No.~RGPIN-2024-03931).

\end{document}